\documentclass[11pt,a4paper]{article}
\usepackage[T1]{fontenc}
\usepackage{lmodern}
\usepackage[left=28mm,right=28mm,top=26mm,bottom=27mm,
            headheight=15pt,headsep=7mm,footskip=12mm]{geometry}
\usepackage{amsmath,amssymb,amsthm,mathtools,booktabs,array,enumitem}
\usepackage[final]{microtype}
\usepackage{fancyhdr,needspace,xcolor}
\usepackage[unicode,bookmarksnumbered=true]{hyperref}
\definecolor{ink}{RGB}{24,66,98}
\hypersetup{colorlinks=true,linkcolor=ink,citecolor=ink,urlcolor=ink}
\fancypagestyle{opening}{\fancyhf{}\fancyfoot[C]{\small\thepage}}
\newtheorem{theorem}{Theorem}[section]
\newtheorem{lemma}[theorem]{Lemma}

\newtheorem{corollary}[theorem]{Corollary}
\theoremstyle{definition}

\numberwithin{equation}{section}
\setlist[enumerate]{leftmargin=*,itemsep=3pt,topsep=4pt}
\allowdisplaybreaks[1]
\AddToHook{env/thebibliography/begin}{\small\raggedright\setlength{\itemsep}{1pt}}

\hypersetup{
  pdftitle={Equal binary digit sums in three-term arithmetic progressions},
  pdfauthor={Chenghe Xu},
  pdfkeywords={binary digit sums, arithmetic progressions, local limit theorem, natural density, binary carries}
}
\title{Equal binary digit sums in three-term arithmetic progressions}
\author{Chenghe Xu}
\date{}
\makeatletter
\newcommand{\printauthors}{\@author}
\makeatother
\begin{document}
\thispagestyle{opening}
\begin{center}
{\LARGE\bfseries Equal binary digit sums in three-term\\[4pt] arithmetic progressions\par}
\vspace{7pt}
{\large\printauthors\par}
\end{center}

\begin{abstract}
For each positive integer $t$, let $E_t$ be the natural density of
integers $n\ge0$ for which $n,n+t,n+2t$ have the same number of
ones in binary. We prove that such a triple exists exactly when the
odd part of $t$ lies outside $\{1,5,11\}$. In that case $E_t$ is
bounded above and below by absolute positive constants times
$1/M(t)$, where $M(t)$ counts the runs of ones in the binary
expansion of $t$.
To obtain the leading term, we study the two successive changes in
digit sum along the progression. By tracking the carries in the
additions of $t$ and $2t$, we prove a bivariate local limit theorem
as $M(t)$ tends to infinity. The Gaussian approximation has absolute
error $o(1/M(t))$ uniformly over all integer pairs of changes.
At the origin this gives $E_t\sim 1/(\pi\sqrt{3}\,v(t))$, where
$v(t)$ is the variance of the first change.
\end{abstract}

{\footnotesize\noindent\textbf{Keywords.} Binary digit sums, arithmetic progressions, local limit theorem, natural density, binary carries.\par}

\section{Introduction}

The three integers $3,6,9$ have binary expansions $11,110,1001$.
Each contains two ones. More generally, for $k\ge2$ the
progression with first term $3$ and common difference $2^k-1$ is
\[
                 3,\qquad 2^k+2,\qquad 2^{k+1}+1.
\]
Again each term has two ones. Adding $2^{k+2}h$ to all three
terms, for any integer $h\ge0$, appends the same digits on the
left of their $(k+2)$-bit expansions. This gives a set of
starting integers of density $2^{-k-2}$, which tends to zero as $k$
grows. We will show that the density of \emph{all} starting integers
giving equal weights stays bounded away from zero. For the common
difference $5$, no starting integer works.

Let $s(n)$ denote the number of ones in the binary expansion of a
nonnegative integer $n$, also called its \emph{binary digit sum} or
\emph{weight}. We set $s(0)=0$. For each positive integer $t$, we
study the solutions of
\begin{equation}\label{eq:equal}
                       s(n)=s(n+t)=s(n+2t),\qquad n\ge0.
\end{equation}
We measure their frequency by the natural density
\[
 E_t=\lim_{N\to\infty}\frac{1}{N}
       \#\{0\le n<N:s(n)=s(n+t)=s(n+2t)\}.
\]

Spiegelhofer and Stoll~\cite{ss} proved that every finite pattern of
digit sums, up to the addition of a common constant, occurs along
some arithmetic progression. In particular, one can find progressions
of any length whose terms all have the same weight. Here we fix the
common difference in advance. Even for three terms, this leaves
both the existence of a solution and the size of $E_t$ to be
determined for each $t$.

\subsection{Equal weights for a fixed common difference}

Two features of the binary expansion of $t$ enter the answer.
Write $t=2^a u$ with $a\ge0$ and $u$ odd. The \emph{odd part} $u$
determines whether a solution exists. The size of a positive density
is governed by the number $M(t)$ of \emph{runs of ones}, that is,
maximal strings of consecutive ones. For instance, $1100111$ has
two runs.

\Needspace{10\baselineskip}
\begin{theorem}\label{thm:main}
For every positive integer $t=2^a u$ with $u$ odd, the density $E_t$
exists and $E_t=E_u$.
\begin{enumerate}[label=\textup{(\roman*)},ref=(\roman*)]
\item\label{part:exist}
If $u\in\{1,5,11\}$, then~\eqref{eq:equal} has no solution and
$E_t=0$. Otherwise the solutions contain an entire residue class
$r\bmod 2^b$ with $b\ge1$ and $r$ odd, and $E_t>0$.
\item\label{part:bounds}
There are absolute constants $c,C>0$ such that for every $t$ with
$E_t>0$,
\[
                    \frac{c}{M(t)}\le E_t\le\frac{C}{M(t)} .
\]
\end{enumerate}
\end{theorem}

The differences $2^k-1$ and $(4^k-1)/3$ both have $k$ ones in
binary. In $2^k-1$ the ones form a single run, so $E_{2^k-1}\ge c$
for every $k\ge2$. In $(4^k-1)/3$ they alternate with zeros. Each
one forms a separate run, so the density is of order $1/k$ as
$k$ grows.

\subsection{A local limit theorem for two successive changes in weight}

To refine the estimate for $E_t$, we study both changes in weight
along the progression,
\[
 X_t(n)=s(n+t)-s(n),\qquad Y_t(n)=s(n+2t)-s(n+t).
\]
For integers $x,y$, let $p_t(x,y)$ be the natural density of $n\ge0$
for which $X_t(n)=x$ and $Y_t(n)=y$. Thus $E_t=p_t(0,0)$.
These densities form a probability distribution on $\mathbb Z^2$,
as we show in Section~\ref{sec:residue}. Let $v(t)$ be the variance
of the first change.

Since $Y_t(n)=X_t(n+t)$ and translation preserves natural density,
both changes have the same distribution. Emme and
Prikhod'ko~\cite{ep} described it using matrices that record carries.
Emme and Hubert~\cite{eh} proved a central limit theorem for differences
obtained from typical binary sequences. Hosten, Janvresse and de la Rue~\cite{hjr} obtained a
central limit theorem in every integer base as the number of digit
blocks grows. In base two, Spiegelhofer and
Wallner~\cite[Theorem~1.2]{sw} gave a local normal approximation
for each possible value of a single change.

Even the full distribution of a single change does not determine
whether the two changes can vanish together.
For instance, the binary expansions $1011$ of $11$ and $1101$ of
$13$ are reversals of each other. By Morgenbesser and
Spiegelhofer~\cite[Corollary~2]{ms}, $X_{11}$ and $X_{13}$ have the
same distribution. Yet $E_{11}=0$ by Theorem~\ref{thm:main}\,\ref{part:exist},
while for $t=13$ the three terms $45,58,71$ all have weight four.
In fact, $E_{13}=1/64$, as we show in Section~\ref{sec:residue}.

Spiegelhofer and Stoll~\cite[Problem~1, p.~48]{ss} asked for a
multivariate normal approximation to the changes $s(n+jt)-s(n)$
along a progression for most differences $t$. For three terms,
their pair is $(X_t(n),X_t(n)+Y_t(n))$, which takes the value
$(x,x+y)$ with density $p_t(x,y)$. We obtain a local approximation
for every sequence of differences with $M(t)\to\infty$.

\Needspace{7\baselineskip}
\begin{theorem}[Uniform bivariate local limit theorem]\label{thm:local}
As $M(t)\to\infty$,
\begin{equation}\label{eq:local}
 \sup_{(x,y)\in\mathbb Z^2}
 \left|v(t)\,p_t(x,y)-
 \frac{1}{\pi\sqrt{3}}\exp\!\left(-\frac{2(x^2+xy+y^2)}{3v(t)}\right)
 \right|\longrightarrow 0.
\end{equation}
\end{theorem}

The absolute error in $p_t(x,y)$ is $o(1/v(t))$ uniformly in $x,y$.
For fixed $A>0$ the exponential in~\eqref{eq:local} stays bounded
away from zero on $|x|,|y|\le A\sqrt{v(t)}$, so the relative error
there also tends to zero uniformly. Setting $x=y=0$ gives the
asymptotic formula for equal weights.

\Needspace{4\baselineskip}
\begin{corollary}\label{cor:equal}
Along every sequence of differences with $M(t)\to\infty$,
\begin{equation}\label{eq:main-asympt}
                    E_t\sim\frac{1}{\pi\sqrt{3}\,v(t)} .
\end{equation}
\end{corollary}

For each fixed $K\ge1$, the differences with $M(t)\le K$ have natural
density zero. Indeed, for $j\ge1$ exactly $\binom{L+1}{2j}$ integers
in $[1,2^L)$ have $j$ runs of ones. Their $2j$ endpoints are chosen from the
$L+1$ boundaries of the $L$ digits, allowing leading zeros. The sum
of these counts over $1\le j\le K$ grows only polynomially in $L$.

\subsection{Outline of the proofs}

To decide when $(X_t(n),Y_t(n))$ can equal $(0,0)$, we remove the
last binary digit of each term. This can turn the two equal gaps
into gaps differing by one. Keeping these auxiliary triples in the
recursion of Lemma~\ref{lem:rec} allows us to find all the exceptions in
Theorem~\ref{thm:main}\,\ref{part:exist}.

In Section~\ref{sec:carries} we follow the carries in the additions
of $t$ and $2t$ to the same input. This gives a joint normal limit
on the scale $\sqrt{v(t)}$. To distinguish neighboring integer
pairs, we show how to change either coordinate by one while keeping
the other fixed. The operation uses just four input digits and
preserves both outgoing carries. It gives a bound on the
characteristic function that works for all target pairs at once.

Lemma~\ref{lem:variance} gives $M(t)\le v(t)\le4M(t)$. Thus the
absolute error in the approximation to $p_t(x,y)$ is $o(1/M(t))$,
and Corollary~\ref{cor:equal} gives both bounds in
Theorem~\ref{thm:main}\,\ref{part:bounds} for large $M(t)$.
Even a single run can be arbitrarily long, as in the opening
example. We treat bounded $M(t)$ by separating widely spaced groups
of digits. The recursion used for the exceptional differences
supplies changes of weight that cancel across these groups.

\Needspace{7\baselineskip}
\section{The exceptional differences}\label{sec:support}

We prove part~\ref{part:exist} of Theorem~\ref{thm:main}. First we
show that a single solution already gives positive density. This lets
us work with the possible values of $(X_t(n),Y_t(n))$ throughout the
rest of the section.

\subsection{From one solution to a residue class}\label{sec:residue}

Both changes depend mainly on the low binary digits of $n$. Indeed, write
$n=2^b m+r$ with $0\le r<2^b$. If $r+2t<2^b$, all three numbers
have the same high part $m$. Since
\[
 s(n+jt)=s(m)+s(r+jt)\qquad (j=0,1,2),
\]
the pair of changes depends only on $r$.

The example $t=13$ illustrates what happens when a carry reaches
the high part. Write $n=32m+r$ with $0\le r<32$. Since $2t<32$,
at least two consecutive terms have the same high part. For their
low parts, a direct check gives
\[
  s(a)=s(a+13)\quad\Longleftrightarrow\quad a\in\{5,13\}
  \qquad(0\le a<19).
\]
If $r<19$, the first two terms have high part $m$, so $r=5$ or
$13$. We can discard $r=5$ because $s(5)\ne s(31)$. If $r\ge19$,
the last two terms have high part $m+1$ and low parts $r-19$ and
$r-6$. Since $0\le r-19<13$, the same check gives $r-19=5$,
or $r=24$.

For $r=13$ and $r=24$ the triples of low parts are $(13,26,7)$
and $(24,5,18)$, respectively. Within each triple the weights
agree, and both high parts $m$ and $m+1$ occur. Thus the only
remaining condition is $s(m)=s(m+1)$. Adding one turns all
trailing ones into zeros and the next zero into a one, so this
condition holds exactly when $m\equiv1\pmod4$.
The solutions are therefore $n\equiv45,56\pmod{128}$, giving
$E_{13}=2/128=1/64$.

For general $t$ we can avoid enumerating the residue classes by
choosing the digits of $n$ at random. Let
$e_0,e_1,\ldots$ be independent digits, each equally likely to be
$0$ or $1$, starting with the least significant digit. The integer represented by the first $b$
digits,
\[
 U_b=\sum_{i=0}^{b-1}e_i2^i,
\]
is uniform on $\{0,\ldots,2^b-1\}$. We take the empty sum $U_0$ to
be zero. Once $U_b+2t<2^b$, appending
more digits leaves both changes unchanged. For $2^b>2t$ the probability
that this inequality fails is $2t/2^b$, which tends to zero. Thus
$(X_t(U_b),Y_t(U_b))$ is eventually constant with probability one.
Write $(X_t,Y_t)$ for its eventual value.

For any set of integer pairs, the probability that $(X_t,Y_t)$ belongs
to the set equals the natural density of the corresponding starting
integers. To see this, first count only the residue classes
$r<2^b-2t$ modulo $2^b$. Each class has density $2^{-b}$ and the same
probability in our model. The omitted classes have total density and
total probability at most $2t/2^b$. Letting $b$ tend to infinity proves
the assertion. In particular,
\begin{equation}\label{eq:joint}
 p_t(x,y)=\Pr(X_t=x,\ Y_t=y)\qquad ((x,y)\in\mathbb Z^2).
\end{equation}
Any pair of changes attained at a single integer $n$ occurs with positive
probability, since we can take $2^b>n+2t$ and keep the low $b$ digits of
$n$ fixed.
The existence of these densities also follows from the refinement of
B\'esineau's lemma~\cite[Lemme~1]{besineau} by Drmota, Kauers and
Spiegelhofer~\cite[Lemma~2.1]{dks}, applied to the shifts $t$ and $2t$.

Two symmetries reduce the problem further. First, if $t=2^a u$ with
$u$ odd, then the lowest $a$ digits are the same in all three numbers.
Removing them gives
\[
 \bigl(X_t(n),Y_t(n)\bigr)
   =\bigl(X_u(\lfloor n/2^a\rfloor),Y_u(\lfloor n/2^a\rfloor)\bigr).
\]
In particular $E_t=E_u$. Second, for any $n$ with $n+2t<2^b$, set
$n'=2^b-1-(n+2t)$. For $j=0,1,2$,
\[
 s(n'+jt)=b-s\bigl(n+(2-j)t\bigr),
\]
because subtracting a number from $2^b-1$ complements its $b$ digits.
Thus the pair at $n'$ is the pair at $n$ in reverse order, and $n'$
has the opposite parity to $n$. In particular, if a solution exists,
there is an odd solution. Fixing its low $b$ digits as above then gives
an entire odd residue class of solutions.

\subsection{Removing the last digit}

When $t$ is odd, dividing the three terms by two and rounding down
can produce two unequal gaps. We therefore keep track of two kinds of
triples. For $t\ge 0$ and integers $x,y$, let
\begin{itemize}
\item $P_t(x,y)$ mean that the successive changes in weight along
      $n,n+t,n+2t$ are $x,y$ for some integer $n\ge0$,
\item $G_t(x,y)$ mean the same for $n,n+t,n+2t+1$.
\end{itemize}
By Section~\ref{sec:residue}, for $t\ge1$ the assertion $P_t(x,y)$
is equivalent to $p_t(x,y)>0$.
The recurrences of Spiegelhofer and Stoll~\cite[p.~47]{ss} give
the densities for these two triples by taking the offsets $(0,0)$
and $(0,1)$, respectively. We retain only whether each density is
positive. For $P_{2k+1}$ we also use
reverse complementation.

\begin{lemma}\label{lem:rec}
For each integer $k\ge0$,
\begin{align}
 P_{2k}(x,y)
   &\iff P_k(x,y), \label{eq:peven}\\
 P_{2k+1}(x,y)
   &\iff G_k(x-1,y+1)\ \text{or}\ G_k(y-1,x+1), \label{eq:podd}\\
 G_{2k}(x,y)
   &\iff P_k(x,y-1)\ \text{or}\ G_k(x,y+1), \label{eq:geven}\\
 G_{2k+1}(x,y)
   &\iff G_k(x-1,y)\ \text{or}\ P_{k+1}(x+1,y). \label{eq:godd}
\end{align}
\end{lemma}

\begin{proof}
Equation~\eqref{eq:peven} follows by deleting the common last digit.
For $P_{2k+1}$ with $n=2m$, the terms with the last digit deleted are
$m,m+k,m+2k+1$. The three deleted digits are $0,1,0$, so they add
$1$ to the first change and subtract $1$ from the second. This gives
the first branch of~\eqref{eq:podd}. Complementation in reverse order
matches odd starting points with even starting points and interchanges
the two changes, giving the other branch.

For $G_t$, the following table records the result of the same deletion.
The last column lists the contributions of the deleted digits to
the two changes.
\[
\begin{array}{cclcc}
t & n & \text{remaining terms} & \text{deleted digits} & \text{contributions}\\ \hline
2k   &2m   &m,\ m+k,\ m+2k       &0,0,1 &(0,1)\\
2k   &2m+1 &m,\ m+k,\ m+2k+1     &1,1,0 &(0,-1)\\
2k+1 &2m   &m,\ m+k,\ m+2k+1     &0,1,1 &(1,0)\\
2k+1 &2m+1 &m,\ m+k+1,\ m+2k+2   &1,0,0 &(-1,0)
\end{array}
\]
Subtracting the last column from $(x,y)$ yields
\eqref{eq:geven} and~\eqref{eq:godd}. In each row every $m\ge0$ is
allowed, so each implication also holds in reverse.
\end{proof}

Two initial cases are useful. Adding one changes the weight by
$1-j$ when the number ends in exactly $j$ ones. Hence $G_0(x,y)$
holds exactly for $x=0$ and $y\le1$. For three consecutive integers
starting at $2m$, the first change is $1$ and the second is
$s(m+1)-s(m)-1$. All nonpositive integers occur as the second change.
Reverse complementation supplies the odd starting points. Consequently
\begin{equation}\label{eq:pbase}
 P_1(x,y)\quad\Longleftrightarrow\quad
 (x,y)=(1,-j)\ \text{or}\ (-j,1)\quad\text{for some }j\ge0.
\end{equation}

\subsection{Solving the recurrences}

For the equal-weight problem the two branches of~\eqref{eq:podd}
coincide. Our task for an odd difference $2q+1$ is therefore to decide
\begin{equation}\label{eq:target}
 P_{2q+1}(0,0)\iff G_q(-1,1).
\end{equation}
The recursions sometimes require a larger drop in the first coordinate.
The next lemma handles all such drops at once. Its first assertion
with $d=1$ will also let us cancel changes of weight in
Section~\ref{sec:bounded}.

\Needspace{6\baselineskip}
\begin{lemma}\label{lem:drops}
For every integer $d\ge1$, the following hold.
\begin{enumerate}
\item $P_t(-d,1)$ holds for every $t\ge1$.
\item $G_t(-d,2)$ holds whenever $t\ge0$ and $t+1$ is not a power of two.
\end{enumerate}
\end{lemma}

\begin{proof}
We prove the two assertions together by induction on $t$, at each
stage treating all $d\ge1$. There is no assertion for $t=0$, since
$1=2^0$. At $t=1$ only the first assertion is needed, and it follows
from~\eqref{eq:pbase}.

Take $t\ge2$ and suppose both assertions hold for smaller indices.
If $t=2k$, then $P_k(-d,1)$ gives $P_{2k}(-d,1)$ by~\eqref{eq:peven}
and $G_{2k}(-d,2)$ by~\eqref{eq:geven}.

Let $t=2k+1$. To prove the second assertion when $t+1$ is not a
power of two, note that $k+1=(t+1)/2$ is not a power of two either.
The induction hypothesis gives $G_k(-d-1,2)$, and~\eqref{eq:godd}
gives $G_{2k+1}(-d,2)$.

For the first assertion, the two alternatives in~\eqref{eq:podd} are
\[
        G_k(-d-1,2)\qquad\text{and}\qquad G_k(0,1-d).
\]
The first holds by induction if $k+1$ is not a power of two. Otherwise
$k\ge1$ is odd, and $(k+1)/2$ is a power of two. Repeated use
of~\eqref{eq:peven} reduces $P_{(k+1)/2}(1,1-d)$ to
$P_1(1,1-d)$, which holds by~\eqref{eq:pbase}. The second branch
of~\eqref{eq:godd} now gives $G_k(0,1-d)$.
\end{proof}

\begin{proof}[Proof of Theorem~\ref{thm:main}\,\ref{part:exist}]
By~\eqref{eq:target}, it remains to determine which $q\ge0$ admit
$G_q(-1,1)$. We first establish two sufficient conditions for
$G_q(-d,1)$.

If $q=2k+1$ and $d\ge2$, the second branch of~\eqref{eq:godd}
requires $P_{k+1}(1-d,1)$. This holds by Lemma~\ref{lem:drops}
because $d-1\ge1$.

If $q=2k\ge4$, we claim that $G_q(-d,1)$ holds for every $d\ge1$.
By~\eqref{eq:geven} it suffices to obtain either $P_k(-d,0)$ or
$G_k(-d,2)$. The latter follows from Lemma~\ref{lem:drops} unless
$k+1$ is a power of two. In that case $k=2^b-1$ for some $b\ge2$.
Thus $(k-1)/2=2^{b-1}-1$ is odd, and the preceding paragraph gives
$G_{(k-1)/2}(-d-1,1)$. This implies $P_k(-d,0)$
by~\eqref{eq:podd}.

Now set $d=1$. The even indices $q\ge4$ are settled. For odd $q$,
equation~\eqref{eq:godd} reads
\[
 G_{2k+1}(-1,1)\iff G_k(-2,1)\ \text{or}\ P_{k+1}(0,1).
\]
The first alternative holds for odd $k$ and for even $k\ge4$ by
the two sufficient conditions. When $k=0$, the second alternative
holds by~\eqref{eq:pbase}. The only undecided indices $q$ are
therefore $0,2,5$.

We check these three indices directly. First, $G_0(-1,1)$ fails.
At index one,~\eqref{eq:godd} gives
\[
 G_1(x,y)\iff G_0(x-1,y)\ \text{or}\ P_1(x+1,y).
\]
The initial cases rule out all three pairs $(-1,2),(-2,2),(0,1)$
for $G_1$. For $d=1,2$ neither $P_1(-d,0)$ nor $G_1(-d,2)$
holds, so~\eqref{eq:geven} rules out $G_2(-d,1)$.
Also $P_3(0,1)$ would require $G_1(-1,2)$ or $G_1(0,1)$,
both of which have just been excluded. It follows from~\eqref{eq:godd}
that $G_5(-1,1)$ fails as well.

By~\eqref{eq:target}, the exceptional odd differences are precisely
$1,5,11$. Removing the common low digits and fixing an odd residue
class as in the first subsection proves part~\ref{part:exist}.
\end{proof}

\section{Binary carries and fluctuations}\label{sec:carries}

We turn from the existence of solutions to the probabilities
$p_t(x,y)$ in~\eqref{eq:joint}.
The role of $M(t)$ is already visible in the first addition.
Within a run of equal digits of $t$, once an input bit is left
unchanged, so are all subsequent bits in that run. We use this
observation to estimate $v(t)$ and then study the joint distribution
of the two changes on the scale $\sqrt{v(t)}$.

We use the independent digits of Section~\ref{sec:support} and write
$\mathbb E$ for expectation, $\operatorname{Var}(W)=\mathbb E(W-\mathbb E W)^2$
for variance, and
$\operatorname{Cov}(W,Z)=\mathbb E(WZ)-\mathbb E W\,\mathbb E Z$
for covariance. The covariance matrix of a pair consists of
the two variances on the diagonal and their covariance in the other
two entries. A centered normal pair has mean zero and every linear
combination of its coordinates is normally distributed.

\subsection{Two additions with the same input}

Write $t=\sum_{i\ge0}a_i2^i$, with $a_i\in\{0,1\}$ and all sufficiently
high digits zero. To add $t$ and $2t$ to the original input in parallel,
we add $a_i$ in the first calculation and $2a_i$ in the second at
position $i$. The second calculation is valid because
$\sum_i(2a_i)2^i=2t$. It allows a carry of size two.

Let $c_i,d_i$ be the two incoming carries at position $i$, starting
with $c_0=d_0=0$. The output digits $f_i,g_i\in\{0,1\}$ and the new
carries are determined by division by two,
\begin{equation}\label{eq:digit}
 e_i+a_i+c_i=f_i+2c_{i+1},\qquad
 e_i+2a_i+d_i=g_i+2d_{i+1}.
\end{equation}
At any position the carry pair belongs to
\[
             \{(0,0),(0,1),(1,1),(1,2)\}.
\]
Indeed, $c_i$ and $d_i$ are obtained by dividing
$U_i+(t\bmod 2^i)$ and $U_i+2(t\bmod 2^i)$ by $2^i$ and taking the
integer parts. The first quotient is less than two, and the second
is at least as large and differs from it by less than one before rounding.

Position $i$ contributes the vector
\[
             Z_i=(f_i-e_i,\ g_i-f_i)
\]
to $(X_t,Y_t)$. Only finitely many $Z_i$ are nonzero with probability
one. Once the position is above the top digit of $t$, a nonzero
incoming carry at $i$ occurs exactly when $U_i+2t\ge2^i$. This has
probability $2t/2^i$ for $2^i>2t$. In particular the last position
with a nonzero contribution has a geometrically decreasing tail for
each fixed $t$. This justifies taking expectations and second moments
of the sums of digit contributions by first using finite sums.

Given the input digits below position $i$, the incoming carries are
fixed. Switching $e_i$ from zero to one complements both output
digits in~\eqref{eq:digit}. Thus the two equally likely values of $Z_i$
are negatives of one another. The conditional mean is zero. It follows
that all the coordinates of $Z_i$ have mean zero and that coordinates
from different positions have covariance zero. For the latter
assertion, condition on the input below the later position. The
earlier contribution is then fixed and the later one still has
conditional mean zero.

\subsection{The variance and the number of runs}

The variance bounds in the next lemma are known. Comparing the
recurrences in~\cite[Eq.~(4)]{vdc} and
\cite[Theorem~1.2]{sw} shows that $v(t)$ is twice the quantity
estimated by Spiegelhofer~\cite[Lemma~3.1]{vdc} for the van der
Corput sequence.

The bounds also follow from Hosten, Janvresse and de la Rue~\cite{hjr}.
In base two their nonzero blocks are precisely the runs of ones,
so their Proposition~3.8 gives $v(t)\le4M(t)$. The expansion of
$2t$ begins with a one and ends with a zero, hence has $2M(t)$
blocks in total. Their Theorem~1.2 then gives $v(2t)\ge M(t)$,
and deleting the lowest input bit gives $v(2t)=v(t)$. We give a
direct proof by counting the bits that change in the first addition.

\begin{lemma}\label{lem:variance}
Both $X_t$ and $Y_t$ have mean zero. Their covariance matrix is
\[
 v(t)\Sigma,\qquad
 \Sigma=\begin{pmatrix}1&-1/2\\-1/2&1\end{pmatrix},
 \qquad M(t)\le v(t)\le4M(t).
\]
\end{lemma}

\begin{proof}
Since the contributions at distinct positions are uncorrelated,
\[
 v(t)=\operatorname{Var}(X_t)=
 \sum_{i\ge0}\mathbb E(f_i-e_i)^2=\sum_{i\ge0}\Pr(f_i\ne e_i).
\]
We count the positions where the first addition flips the input bit.
A flip occurs exactly when $a_i\ne c_i$. If a bit in a run of equal
digits of $t$ does not flip, then $a_i=c_i$, and~\eqref{eq:digit}
gives $c_{i+1}=a_i$. No later bit in that run flips. At a position
that does flip we have $a_i+c_i=1$, whence $c_{i+1}=e_i$. If the run
continues, the probability of another flip is $1/2$. Thus each run
contributes at most $1+1/2+1/4+\cdots=2$ expected flips.
The initial low zeros give none. Starting from the first one and
including the final infinite run of zeros gives $2M(t)$ runs, proving
the upper bound.

For each run of ones, consider its last one and the next zero in the
order of reading. If this one does not flip, its outgoing carry is one,
so that the next zero flips. These pairs of positions are disjoint.
This proves the lower bound.

A fixed translation of the starting integer preserves natural density,
so $Y_t$ has the same distribution as $X_t$. Also $X_t+Y_t$ is the
change for the difference $2t$, which has the same law as $X_t$ by
deletion of the low bit. Expanding
$\operatorname{Var}(X_t+Y_t)=v(t)$ gives
$\operatorname{Cov}(X_t,Y_t)=-v(t)/2$.
\end{proof}

The negative covariance explains the sign of the cross term
in~\eqref{eq:local}. Indeed,
\[
 \det\Sigma=\frac34,\qquad
 \Sigma^{-1}=\frac43\begin{pmatrix}1&1/2\\1/2&1\end{pmatrix}.
\]
The centered normal distribution with covariance matrix $\Sigma$
therefore has density
\begin{equation}\label{eq:gaussian}
 g(u,w)=\frac{1}{\pi\sqrt3}
          \exp\!\left(-\frac{2}{3}(u^2+uw+w^2)\right).
\end{equation}
We first study the pair $(X_t,Y_t)$ divided by $\sqrt{v(t)}$.
In Section~\ref{sec:local} we will compare the probability of
each integer pair $(x,y)$ with $g(x/\sqrt{v(t)},y/\sqrt{v(t)})/v(t)$.

\subsection{The normal limit}

For a single change, Hosten, Janvresse and de la
Rue~\cite[Section~4]{hjr} split the addition into contributions
from the nonzero blocks of $t$. They bound the dependence between
distant blocks by estimating how far a carry can travel. Here
both additions use the same input. We follow the two carries
together, one digit at a time, and estimate how long the effect
of the incoming carry pair can persist.

We use the joint characteristic function
\[
 \phi_t(\theta)=\mathbb E\exp\bigl(\mathrm i(\theta_1 X_t+
                  \theta_2 Y_t)\bigr),\qquad
 \theta=(\theta_1,\theta_2)\in\mathbb R^2,\qquad \mathrm i^2=-1 .
\]
For a vector $\xi$ we write $|\xi|$ for its Euclidean length and
$\xi\cdot z$ for the usual scalar product. Superscript $\mathsf T$ denotes
transpose. A sequence of random variables converges in probability
to a constant if, for every $\varepsilon>0$, the probability of
differing from that constant by more than $\varepsilon$ tends to zero.
We write $f=O(g)$ if $|f|\le Cg$ for a constant $C$ in the range
under consideration. A subscript indicates allowed dependence of $C$.

For any fixed direction $\xi$, a digit contributes one of two
opposite values to $\xi\cdot(X_t,Y_t)$. The magnitude of the
contribution depends on earlier digits through the carries.
The key step below is to show that the sum of the squared
contributions concentrates around its mean. This will give
convergence to the characteristic function of the centered normal
pair with covariance matrix $\Sigma$.

\begin{lemma}\label{lem:small}
For every fixed $\xi\in\mathbb R^2$, as $M(t)\to\infty$,
\[
 \phi_t\bigl(\xi/\sqrt{v(t)}\bigr)
       \longrightarrow \exp(-\xi^{\mathsf T}\Sigma\xi/2).
\]
\end{lemma}

\begin{proof}
Throughout the proof $v=v(t)$ tends to infinity by
Lemma~\ref{lem:variance}. The variance of the normalized projection
$\xi\cdot(X_t,Y_t)/\sqrt v$ is $T=\xi^{\mathsf T}\Sigma\xi$.
The square $Q_i=(\xi\cdot Z_i)^2$ is already determined just before
we read $e_i$, since the two possible values of $Z_i$ are opposites.
We have $0\le Q_i\le 2|\xi|^2$ and
\[
                   \sum_{i\ge0}\mathbb E Q_i=vT .
\]
We first show that the random sum $\sum_i Q_i$ is close to its mean.
The reason is that an incoming carry rarely affects digits far above it.

Consider two possible carry pairs entering position $i$. Use the same
random digits from position $i$ through $j-1$ in the two calculations,
where $j>i$. The integer encoded by these $j-i$ input digits is
uniform on $\{0,\ldots,2^{j-i}-1\}$. The carry leaving this block in
the first addition is the integer part of
\[
 \frac{\text{input block}+\text{block of }t+\text{incoming carry}}
      {2^{j-i}}.
\]
The two incoming carries for this addition differ by at most one.
Thus the outgoing carries can differ for at most one input block.
For the second addition the block of $t$ is doubled and the incoming
carries differ by at most two. Hence the probability of different
carry pairs at position $j$ is at most $3\cdot2^{i-j}$.

Let $\mathcal F_i$ denote the information in $e_0,\ldots,e_{i-1}$.
The calculation just made bounds the difference in the expected value
of $Q_j$ between any two histories below $i$. Averaging over one history
and using $Q_j\le2|\xi|^2$ gives
\[
 \left|\mathbb E(Q_j\mid\mathcal F_i)-\mathbb E Q_j\right|
       \le 6|\xi|^2 2^{i-j}.
\]
As $Q_i$ is determined by $\mathcal F_i$, multiplying by $Q_i$ and
taking expectations bounds $|\operatorname{Cov}(Q_i,Q_j)|$ by
$6|\xi|^2 2^{i-j}\mathbb E Q_i$. On the diagonal,
$\operatorname{Var}(Q_i)\le 2|\xi|^2\mathbb E Q_i$. Summing first
over $j>i$ and then over $i$ yields
\[
 \operatorname{Var}\left(\sum_i Q_i\right)
       \le 14|\xi|^2\sum_i\mathbb E Q_i=14|\xi|^2vT.
\]
Consequently $\sum_i Q_i/v$ converges in probability to $T$, by
Chebyshev's inequality.

We next pass from squared contributions to the characteristic
function. To keep all exponential factors bounded, stop just before
the first digit that would take the running sum of $Q_i/v$ above
$T+1$. The decision to keep digit $i$ uses only $\mathcal F_i$.
Since the terms are nonnegative, the probability of ever stopping
tends to zero by the preceding variance estimate.

To see the purpose of the next calculation, recall that the two signs
at one position are equally likely. Averaging a complex exponential over
these signs gives a cosine. Its quadratic term is canceled by multiplying
by the exponential of half the squared step. We can perform this
cancellation one position at a time.

Let $S_m$ be the sum of the retained $\xi\cdot Z_i/\sqrt v$ for
$i<m$ and let $H_m$ be the corresponding sum of $Q_i/v$. Initially
both are zero. Consider the complex quantity
\[
                 W_m=\exp(\mathrm i S_m+H_m/2).
\]
If digit $m$ is retained, the two possible increments of $S_m$ are
$\pm\sqrt{Q_m/v}$, with equal probabilities. Therefore
\[
 \mathbb E(W_{m+1}\mid\mathcal F_m)
      =W_m\,\exp\bigl(Q_m/(2v)\bigr)\cos\sqrt{Q_m/v}.
\]
On a discarded digit $W_{m+1}=W_m$. The Taylor expansions at zero give
$\exp(x/2)\cos\sqrt{x}=1+O(x^2)$ for $0\le x\le1$. This applies for
all large $v$ since $Q_m\le2|\xi|^2$. Also $|W_m|\le\exp((T+1)/2)$.
The sum of the absolute errors in the expectations is thus bounded by
a constant depending only on $\xi$ times
\[
 \frac{1}{v^2}\sum_m\mathbb E Q_m^2
 \le \frac{2|\xi|^2}{v^2}\sum_m\mathbb E Q_m
 =\frac{2|\xi|^2 T}{v}.
\]
The sums $S_m,H_m$ eventually stabilize with probability one. Calling
their limits $S,H$, we can sum the errors and pass to the limit by
bounded convergence to obtain
$\mathbb E\exp(\mathrm i S+H/2)=1+O_\xi(v^{-1})$.

Finally, $H$ converges in probability to $T$, since stopping has
probability tending to zero. As $0\le H\le T+1$, we also have
$\mathbb E|\exp(H/2)-\exp(T/2)|\to0$. Replacing $\exp(H/2)$ in
the last expectation by $\exp(T/2)$ now gives
$\mathbb E\exp(\mathrm i S)\to\exp(-T/2)$. Removing the stopping
rule changes this expectation by at most twice the probability of
stopping. This proves the lemma.
\end{proof}

\Needspace{12\baselineskip}
\section{The uniform local limit theorem}\label{sec:local}

Lemma~\ref{lem:small} describes fluctuations on the scale
$\sqrt{v(t)}$. The probability of a single pair of integers requires
more information. For example, a distribution supported on even
values in one coordinate could have the same scaled limit.

Fix $(x,y)\in\mathbb Z^2$. For any integer $h$, the average of
$\exp(\mathrm i h u)$ over $-\pi\le u\le\pi$ is one if $h=0$ and
zero otherwise. Applying this identity to $X_t-x$ and $Y_t-y$
and averaging over the input gives the inversion formula
\begin{equation}\label{eq:inversion}
 p_t(x,y)=\frac{1}{(2\pi)^2}\int_{[-\pi,\pi]^2}
      e^{-\mathrm i(\theta_1 x+\theta_2 y)}\phi_t(\theta)\,d\theta.
\end{equation}
The target $(x,y)$ enters only through a factor of modulus one.
Lemma~\ref{lem:small} describes $\phi_t$ at frequencies of the
form $\xi/\sqrt{v(t)}$ for fixed $\xi$. To control the rest
of the integral, we look for pairs of inputs that change a single
coordinate by one while preserving both outgoing carries. In
coordinate $j$ this produces two terms whose phases differ by
$\theta_j$, giving cancellation whenever $\theta_j\ne0$.

\subsection{Changing four input digits}

For related four-digit block arguments in the study of changes
in binary word counts, see Sobolewski and Spiegelhofer~\cite{blocks}
and Sobolewski~\cite[Section~8]{sob}.

\begin{lemma}\label{lem:block}
Consider four consecutive positions at which the first two digits
of $t$, read from low to high, differ. Fix any incoming carry pair
from~\eqref{eq:digit}. There are two choices of the four input digits
with identical outgoing carries whose total contributions differ by
$(1,0)$. There are also two such choices for $(0,1)$.
\end{lemma}

\begin{proof}
Let $a$ be the integer encoded by the four digits of $t$ in the block,
so that $a\bmod4$ is $1$ or $2$. With incoming carries $(c,d)$ and
an input block $n\in\{0,\ldots,15\}$, the three numbers before
discarding the outgoing carries are
\[
                     n,\qquad n+a+c,\qquad n+2a+d .
\]
The low four bits of these numbers are the three digit strings
whose weights we compare. The integer parts after division by $16$
are the outgoing carries, with zero for the input itself.

Here is the operation we use. Fix $r\in\{0,1,2\}$ and the lowest $r$
input bits, represented by an integer $0\le m<2^r$. At position $r$,
the last two numbers differ from the input digit by the following
two bits, computed modulo two.
\[
 \left(\left\lfloor\frac{m+a+c}{2^r}\right\rfloor\bmod 2,\
       \left\lfloor\frac{m+2a+d}{2^r}\right\rfloor\bmod 2\right).
\]
For the pair $(1,1)$ the input alone differs from the other two
digits. For the pair $(0,1)$ the digit of the last number alone differs.

In either case choose the input bit at position $r$ so that the
exceptional digit is one and the other two are zero. Choose the input
bit at $r+1$ so that the next digit of the exceptional number is zero.
This is always possible. Once the lower bits have been chosen, toggling
the input bit at $r+1$ toggles all three digits at $r+1$. Any higher
input bits can be set to zero.

Now increase $n$ by $2^r$. Each of our three numbers increases by
$2^r$. The exceptional number changes its bits in positions $r+1,r$
from $01$ to $10$, so its weight stays the same. In each other number,
the zero in position $r$ becomes a one, increasing the weight by one.
No change propagates beyond $r+1\le3$. Thus the input remains in the
block and neither outgoing carry changes. The changes in the three
weights are $(0,1,1)$ for the first pair and $(1,1,0)$ for the second.
The corresponding changes in the two successive differences are
$(1,0)$ and $(0,-1)$. Interchanging the two inputs gives $(0,1)$
in the second case.

\Needspace{15\baselineskip}
It remains to find both pairs of bits. The table gives a choice of
$(r,m)$ for each possible pair of offsets modulo four. For instance,
in the first row taking $r=1$ makes the second offset bit equal to one
for both $m=0$ and $m=1$, while the first offset bit is $m$.
\[
\begin{array}{c|cc}
 (a+c,\,2a+d)\bmod4 & (r,m)\text{ for }(1,1)&(r,m)\text{ for }(0,1)\\ \hline
 (1,2)&(1,1)&(1,0)\\
 (1,3)&(0,0)&(1,0)\\
 (2,3)&(1,0)&(0,0)\\
 (2,1)&(1,1)&(0,0)\\
 (3,1)&(0,0)&(1,1)\\
 (3,2)&(1,0)&(1,1)\\
 (2,0)&\multicolumn{2}{c}{r=2,\quad m=0\ \text{and}\ 2}
\end{array}
\]
The first column follows by combining the two values of $a\bmod4$
with the four possible carry pairs. In the last row, either
$a\equiv1\pmod4$ and $(c,d)=(1,2)$, or $a\equiv2\pmod4$ and
$(c,d)=(0,0)$. Thus $2a+d\equiv4\pmod8$ in both cases.
The choices $m=0,2$ keep its bit at position two equal to one.
Since $a+c$ is $2$ or $6$ modulo eight, these choices give opposite
bits at position two of $m+a+c$. Hence both desired pairs occur.
\end{proof}

\subsection{An integrable bound on the characteristic function}

\begin{lemma}\label{lem:decay}
There is an absolute constant $c>0$ such that, for every $t\ge1$ and
every $\theta\in[-\pi,\pi]^2$,
\[
                |\phi_t(\theta)|\le\exp(-cM(t)|\theta|^2).
\]
\end{lemma}

\begin{proof}
Of the adjacent digit changes in $t$, count the passage from one to
zero at the end of each run of ones, including the highest run.
Also count the passage from zero to one at the start of every run
after the first. These give $2M(t)-1$ positions at which we may start
a block as in Lemma~\ref{lem:block}. At least $(2M(t)-1)/4$ of
these positions have the same residue modulo four. Their four-digit
blocks do not overlap.

We estimate the effect of one such block by averaging from high to low.
Suppose the expected complex exponential from all positions above the
block has modulus at most $B$ for every possible outgoing carry pair.
This expectation depends on the input in the block only through the
outgoing carries, since all higher random digits are independent.
For a fixed incoming pair, average over the sixteen equiprobable
inputs in the block. Each gives its own complex exponential times
one of the expectations from above.

Choose $j\in\{1,2\}$ with $|\theta_j|$ maximal.
Lemma~\ref{lem:block} gives two inputs with the same expectation
from above and with phases differing by $\theta_j$. Their sum has
modulus at most $B|1+\exp(\mathrm i\theta_j)|=2B\cos(\theta_j/2)$.
The other fourteen terms contribute at most $14B$. Including this
block therefore replaces $B$ by at most
\[
 B\left(1-\frac{1-\cos(\theta_j/2)}8\right).
\]
For $|x|\le\pi$, the inequality $\sin u\ge2u/\pi$ for
$0\le u\le\pi/2$ gives
$1-\cos(x/2)=2\sin^2(x/4)\ge x^2/(2\pi^2)$.
As $\theta_j^2\ge|\theta|^2/2$, each chosen block reduces the bound
by a factor at most $\exp(-|\theta|^2/(32\pi^2))$.

Start above the highest chosen block with the trivial bound $B=1$.
Averaging over the digits between chosen blocks never increases the
bound, by the triangle inequality. There are at least $M(t)/4$
chosen blocks, which proves the claim.
\end{proof}

\Needspace{12\baselineskip}
\subsection{Uniform approximation at all lattice points}

\begin{proof}[Proof of Theorem~\ref{thm:local}]
Put $v=v(t)$ and change variables to $\xi=\sqrt v\,\theta$
in~\eqref{eq:inversion}. Define $F_t(\xi)=\phi_t(\xi/\sqrt v)$
on $[-\pi\sqrt v,\pi\sqrt v]^2$ and set $F_t(\xi)=0$ outside this
square. The change of variables gives
\[
 v\,p_t(x,y)=\frac{1}{(2\pi)^2}\int_{\mathbb R^2}
       e^{-\mathrm i(\xi_1 x+\xi_2 y)/\sqrt v} F_t(\xi)\,d\xi .
\]
We will replace $F_t$ by the normal characteristic function
$G(\xi)=\exp(-\xi^{\mathsf T}\Sigma\xi/2)$ and bound the error
independently of $(x,y)$.

By Lemma~\ref{lem:variance}, $v\ge M(t)$, so the squares exhaust
the plane as $M(t)\to\infty$. Lemma~\ref{lem:small} then gives
$F_t(\xi)\to G(\xi)$ for every fixed $\xi$. By Lemma~\ref{lem:decay}
and $v\le4M(t)$,
\[
 |F_t(\xi)|\le \exp\!\left(-c\,\frac{M(t)}{v}|\xi|^2\right)
             \le \exp(-c|\xi|^2/4).
\]
Also $\xi^{\mathsf T}\Sigma\xi=\xi_1^2-\xi_1\xi_2+\xi_2^2
\ge|\xi|^2/2$, so $G(\xi)\le\exp(-|\xi|^2/4)$.
Both bounds are integrable on $\mathbb R^2$. Dominated convergence
therefore gives
\begin{equation}\label{eq:lone}
       \int_{\mathbb R^2}|F_t(\xi)-G(\xi)|\,d\xi\longrightarrow0.
\end{equation}

For any real $u,w$, Fourier inversion for the normal density gives
\[
 \frac{1}{(2\pi)^2}\int_{\mathbb R^2}
     e^{-\mathrm i(\xi_1 u+\xi_2 w)} G(\xi)\,d\xi=g(u,w),
\]
where $g$ is given by~\eqref{eq:gaussian}. To see this directly,
write $\xi^{\mathsf T}\Sigma\xi=(\xi_1-\xi_2/2)^2+3\xi_2^2/4$.
The substitution $\eta=\xi_1-\xi_2/2$ changes the linear term
to $\eta u+\xi_2(w+u/2)$. The two one-dimensional Gaussian
integrals give
\[
 \frac{\sqrt{2\pi}\sqrt{8\pi/3}}{(2\pi)^2}
 \exp\!\left(-\frac{u^2}{2}-\frac{2}{3}(w+u/2)^2\right)=g(u,w).
\]

Take $u=x/\sqrt v$ and $w=y/\sqrt v$. The two inversion integrals
now have the same phase factor, of modulus one. Subtracting them
and taking absolute values gives
\[
 \sup_{(x,y)\in\mathbb Z^2}
 \left|v\,p_t(x,y)-g\!\left(\frac{x}{\sqrt v},\frac{y}{\sqrt v}\right)\right|
 \le \frac{1}{(2\pi)^2}\int_{\mathbb R^2}|F_t(\xi)-G(\xi)|\,d\xi .
\]
The right-hand side tends to zero by~\eqref{eq:lone}, proving~\eqref{eq:local}.
\end{proof}

\section{The density for a bounded number of runs}\label{sec:bounded}

At the origin Theorem~\ref{thm:local} gives
$v(t)E_t\to g(0,0)=1/(\pi\sqrt3)$, as stated in~\eqref{eq:main-asympt}.
Combining this limit with the bounds
$M(t)\le v(t)\le4M(t)$ in Lemma~\ref{lem:variance} gives both
inequalities in Theorem~\ref{thm:main}\,\ref{part:bounds} when $M(t)$ is sufficiently
large. For bounded $M(t)$ the upper bound follows from $E_t\le1$.
It remains to show that, for each fixed number of runs, the positive
values of $E_t$ stay bounded away from zero.

Consider again $t=2^k-1$. This difference has just one run, but the
distance between its two ends grows with $k$. Writing it as
$-1+2^k$ suggests treating the subtraction at the low end and the
addition at the high end separately. A borrow from the subtraction
is unlikely to reach the high end. More generally, each run in
positions $\ell,\ldots,h-1$ contributes $2^h-2^\ell$ to $t$.
This representation leads us to study widely separated shifts
of either sign.

\subsection{The limit for separated shifts}

Spiegelhofer and Stoll~\cite{ss} used concatenation without carries
to add vectors of digit-sum changes. Sobolewski and
Spiegelhofer~\cite{decomp} studied the distribution of a single
change as individual runs grow arbitrarily long. Here we show
that widely separated shifts contribute independently to the
pair of changes in the limit.

We first extend the random pair $(X_t,Y_t)$ to a negative integer
difference $t$. Use the same low digits $U_b$ as in
Section~\ref{sec:support} and form the two changes for
$U_b,U_b+t,U_b+2t$ once $U_b\ge2|t|$. This condition eventually holds
with probability one, because the probability of failure is at most
$2|t|/2^b$ and $U_b$ is nondecreasing. Further digits then make no
difference. For $h>0$ the pair $(X_{-h},Y_{-h})$ has the same law as
$(-X_h,-Y_h)$. Indeed, for $U_b+2h<2^b$ the triple starting at
$2^b-1-U_b$ with difference $-h$ is the digitwise complement of the
triple starting at $U_b$ with difference $h$, in the same order.
Complementing all input digits preserves their joint distribution.

The key is to keep carries from passing between groups of digits.
Hosten, Janvresse and de la Rue~\cite[Lemma~4.3]{hjr} bound the
dependence between blocks in terms of the number of intervening
blocks. In our setting this number can stay fixed while a single
gap grows. We use the length of each gap to bound the probability
that a carry or a borrow crosses it in either addition.

\begin{lemma}\label{lem:separated}
Suppose a sequence of positive differences has the form
\[
 t=\sum_{j=1}^r2^{b_j}u_j,\qquad
 0\le b_1<\cdots<b_r,
\]
where $r$ and the nonzero integers $u_j$ are fixed, and each gap
$b_{j+1}-b_j$ tends to infinity along the sequence.
Let $V_1,\ldots,V_r$ be independent random vectors, with $V_j$
distributed as $(X_{u_j},Y_{u_j})$. Then
\[
                    E_t\longrightarrow
           \Pr(V_1+\cdots+V_r=(0,0)).
\]
\end{lemma}

\begin{proof}
Assign to $u_j$ the input digits from position $b_j$ through
$b_{j+1}-1$ if $j<r$, and to $u_r$ all digits from position $b_r$
onwards. Digits below $b_1$ are unchanged. Extend each finite block
by an independent sequence of fair higher digits, independent also
of all the original input digits. Compute $V_j$ by adding $u_j$ and
$2u_j$ to the corresponding extended block, starting at its own
lowest digit. These random vectors have the required laws and are
independent because they use disjoint sets of random digits.

Consider a finite block of length $b_{j+1}-b_j$. Its integer value
is uniform in the range from zero to $2^{b_{j+1}-b_j}-1$.
Adding $u_j$ can leave this range only at one end, on at most
$|u_j|$ values. Adding $2u_j$ can do so on at most $2|u_j|$ values.
Thus the probability that any finite block produces a carry or a
borrow across its upper boundary is at most
\[
                3\sum_{j<r}|u_j|\,2^{b_j-b_{j+1}},
\]
which tends to zero. Outside this event each block gives exactly
the same changes as in the full addition. Indeed, concatenating its
modified digits with those of the other blocks changes the input
by the sum of the shifted offsets, which is $t$ for the first addition
and $2t$ for the second. The extra higher digits in the finite blocks
make no contribution. Hence the two events whose probabilities we are
comparing agree except on an event of probability tending to zero.
\end{proof}

For $t=2^k-1$, the two shifts are $-1$ and $1$. By the sign rule
and Lemma~\ref{lem:separated}, $E_{2^k-1}$ tends to the probability
that two independent copies of $(X_1,Y_1)$ agree. This is positive
even though $E_1=0$. For instance, both copies can equal $(1,0)$
by~\eqref{eq:pbase}. For general shifts we need to know which
changes can cancel one another.

\Needspace{10\baselineskip}
\subsection{Cancellation among the separated parts}

\begin{lemma}\label{lem:cancel}
For any $r\ge2$ and any nonzero odd integers $u_1,\ldots,u_r$,
the independent vectors of Lemma~\ref{lem:separated} satisfy
\[
                 \Pr(V_1+\cdots+V_r=(0,0))>0 .
\]
\end{lemma}

\begin{proof}
For each positive difference, Lemma~\ref{lem:drops} with $d=1$
and reverse complementation show that both $(-1,1)$ and $(1,-1)$
are attainable. Each occurs with positive probability by the residue
class argument. The extension to negative differences preserves this
pair of alternatives. Thus we can cancel any two vectors with positive
probability, and independence proves the result for even $r$.

Suppose $r$ is odd, so $r\ge3$. If some $|u_j|$ lies outside
$\{1,5,11\}$, then $V_j=(0,0)$ has positive probability by
Theorem~\ref{thm:main}\,\ref{part:exist} and the sign rule for
negative shifts. We can cancel the remaining vectors in pairs.
Otherwise it suffices to keep three vectors and cancel the rest
in pairs.

If some $|u_j|$ is $5$ or $11$, keep that vector among the three.
The triples $10,15,20$ and $12,23,34$ both have weights $2,4,2$.
Thus the pair $(2,-2)$ is attainable for both positive differences.
Reverse complementation supplies $(-2,2)$, so that $(2,-2)$ is also
attainable for their negatives. Choose the two other vectors to be
$(-1,1)$ each.

Finally suppose all three differences have absolute value one.
Up to permuting the vectors and reversing all signs, there are two
possibilities. For three positive differences choose
\[
                    (1,-1),\quad(1,0),\quad(-2,1).
\]
For two positive differences and a negative one choose, in that order,
\[
                    (1,-1),\quad(0,1),\quad(-1,0).
\]
Equation~\eqref{eq:pbase} and the sign rule for negative differences
show that all these choices have positive probability. In both cases
the sum is zero.
\end{proof}

\Needspace{11\baselineskip}
\subsection{The uniform lower bound}

\begin{proof}[Proof of Theorem~\ref{thm:main}\,\ref{part:bounds}]
As shown at the start of this section, it suffices to rule out a
sequence of differences with a fixed number $M\ge1$ of runs such
that $E_t>0$ and $E_t\to0$. Suppose such a sequence exists.

Write each run of ones in positions $l,\ldots,h-1$ as $2^h-2^l$.
The resulting $2M$ signed powers of two have distinct exponents,
since consecutive runs are separated by at least one zero.
List the exponents in increasing order. For each of the $2M-1$
successive gaps we can pass to a subsequence on which it is constant
or tends to infinity. Indeed, a bounded sequence of positive integers
has a constant subsequence, and an unbounded one has a subsequence
tending to infinity. Repeating this choice finitely many times keeps
all the properties already obtained.

Split the list at the gaps tending to infinity. In each resulting
group factor out $2^{b_j}$, where $b_j$ is its smallest exponent.
The remaining signed sum $u_j$ is fixed, because the internal gaps and
the alternating signs are fixed. It is odd, since only the lowest
power gives an odd summand after division. This is exactly the
representation of Lemma~\ref{lem:separated}.

If there is only one group, then $u_1$ is the fixed odd part of
$t$, so $E_t=E_{u_1}>0$ is constant. With two or more groups,
Lemmas~\ref{lem:separated} and~\ref{lem:cancel} give a positive
limit for $E_t$. Both cases contradict $E_t\to0$. This proves
the uniform lower bound and completes the proof of
Theorem~\ref{thm:main}.
\end{proof}

\Needspace{10\baselineskip}

\end{document}